\documentclass[12pt]{amsart}
\usepackage[margin=0.9in]{geometry}
\usepackage{amssymb,amsmath}
\usepackage{needspace}
\numberwithin{equation}{section}
\newtheorem{theorem}{Theorem}[section]
\newtheorem{lemma}[theorem]{Lemma}
\newtheorem{corollary}[theorem]{Corollary}

\theoremstyle{definition}

\newcommand{\Syl}{\operatorname{Syl}}
\newcommand{\Aut}{\operatorname{Aut}}
\newcommand{\GL}{\operatorname{GL}}
\newcommand{\Sp}{\operatorname{Sp}}
\newcommand{\GSp}{\operatorname{GSp}}
\newcommand{\Gal}{\operatorname{Gal}}
\newcommand{\Fitt}{\operatorname{F}}
\newcommand{\FF}{\mathbb F}
\title{Large orbits of Sylow-fixed vectors for solvable groups}
\author[Y. Yang]{Yong Yang}
\address{Department of Mathematics, Texas State University, 601 University Drive, San Marcos, TX 78666}
\email{yang@txstate.edu}
\date{Revised December 28, 2026}
\begin{document}
\begin{abstract}
Let $G$ be a finite solvable group with a normal $p$-complement $K$,
and let $P\in\Syl_p(G)$. If $K\ne1$ and $V$ is a finite faithful
completely reducible $G$-module in characteristic $p$, then there exists
$v\in C_V(P)$ such that $|K:C_K(v)|^2>|K|$. If $p$ is odd, we prove
the stronger conclusion that there exist $v,w\in C_V(P)$ with
$C_K(v)\cap C_K(w)=1$.
\end{abstract}
\maketitle
\section{Introduction}\label{sec:prelim}

Throughout, $\FF$ is a finite field of characteristic $p$.
Unless stated otherwise, $G=KP$ is a finite solvable group with a
normal $p$-complement $K$ and a Sylow $p$-subgroup $P\in\Syl_p(G)$.
Thus $|K|$ is prime to $p$. For a subgroup $H$ acting on a module $V$,
write $C_V(H)$ for its fixed space and $C_H(v)$ for the stabilizer of
$v\in V$. We call $v$ \emph{regular} for $H$ if $C_H(v)=1$.
A \emph{base pair} for $H$ is a pair $(v,w)$ with
$C_H(v)\cap C_H(w)=1$; the vectors need not be linearly independent.

The problem belongs to the classical study of large orbits in finite
linear groups.  Isaacs asked whether, in a faithful coprime linear
action of a finite group $H$ on a finite vector space $V$, there is an
$H$-orbit of size at least $|H|^{1/2}$.  Dolfi proved this when $H$ is
solvable \cite{Dolfi}. Halasi and Podoski later settled the question
for arbitrary coprime linear groups by proving
that every such group has a base pair \cite{HP}.

Malle and Navarro \cite[Question~10.1]{MN} asked for the corresponding
strict inequality in the presence of a normal $p$-complement:
can one find a vector fixed by a Sylow $p$-subgroup whose $K$-orbit
has size greater than $|K|^{1/2}$, when $K\ne1$? When $P=1$, the required strict inequality follows
from the coprime base theorem of Halasi--Podoski and the argument below.
Dolfi and Navarro answered their question when $K$ is nilpotent
\cite[Theorem~1.1 and
Corollary~1.2]{DN}. Gluck proved it when $|G||V|$ is odd
\cite{Gluck}. In this paper we answer the question affirmatively
when $G$ is solvable.

\begin{theorem}\label{thm:main}
Let $G=KP$ be a finite solvable group with a normal $p$-complement $K$ and
$P\in\Syl_p(G)$. If $K\ne1$ and $V$ is a finite faithful completely reducible
$\FF G$-module, then there exists $v\in C_V(P)$ such that
$|K:C_K(v)|^2>|K|$.
\end{theorem}

For odd $p$ we prove the following stronger result.
\begin{theorem}\label{thm:odd-characteristic-completion}
Let $G=KP$ be a finite solvable group with a normal $p$-complement $K$ and
$P\in\Syl_p(G)$. If $p$ is odd and $V$ is a finite faithful completely reducible
$\FF G$-module, then
\begin{equation}\label{eq:B}
\mathcal B:\quad \text{there exist }v,w\in C_V(P)\text{ such that }
C_K(v)\cap C_K(w)=1.
\end{equation}
\end{theorem}
We allow $K=1$ in Theorem~\ref{thm:odd-characteristic-completion}.

\begin{proof}[Proof of Theorems~\ref{thm:main} and~\ref{thm:odd-characteristic-completion}]
Theorem~\ref{thm:finite-list} rules out a counterexample of least dimension
to \eqref{eq:B}, proving Theorem~\ref{thm:odd-characteristic-completion}.
If $p=2$, Theorem~\ref{thm:main} follows from
Theorem~\ref{thm:all-odd-complements}, since $|K|$ is odd.

Suppose $p$ is odd and $K\ne1$. Choose $v,w\in C_V(P)$ as in
Theorem~\ref{thm:odd-characteristic-completion} and write
$K_v=C_K(v)$ and $K_w=C_K(w)$, with $|K_v|\le|K_w|$.
Then $|K_v|^2\le |K_v||K_w|=|K_vK_w|\le|K|$.
If $K_vK_w\ne K$, the vector $v$ suffices.
If $K_vK_w=K$, Dolfi--Navarro \cite[Lemma~2.1]{DN} gives
$C_K(v+w)=K_v\cap K_w=1$, since $p\nmid|K|$.
Thus $v+w\in C_V(P)$ has a $K$-orbit of size $|K|$, and $|K|>1$
gives the strict inequality.
\end{proof}

We first reduce to irreducible modules and then, using the coloring
theorem in Section~\ref{sec:coloring}, to primitive modules.
Section~\ref{sec:odd} proves Theorem~\ref{thm:all-odd-complements}
independently of the base-pair theorem. For odd $p$,
Sections~\ref{sec:primitive} and~\ref{sec:tensor} show that a minimal
counterexample has a single irreducible quasiprimitive symplectic
section on which $P$ acts faithfully. The fixed-space estimates of
Section~\ref{sec:counting} and the order bounds of
Section~\ref{sec:finite} then give Theorem~\ref{thm:finite-list}.

\subsection*{Preliminary reductions}
For $W\subseteq V$, write $C_H(W)$ for its pointwise stabilizer.
The subspace $[V,H]$ is spanned by the differences $v^h-v$ with
$v\in V$ and $h\in H$. We write $\FF[H]$ for the subalgebra of
$\operatorname{End}_{\FF}(V)$ generated by the action of $H$.
As usual, $\Fitt(H)$ denotes the Fitting subgroup of $H$ and
$O_r(H)$ its largest normal $r$-subgroup for a prime $r$.

An irreducible module is \emph{primitive} if it has no nontrivial
direct-sum decomposition permuted by the group. It is
\emph{quasiprimitive} if its restriction to every normal subgroup
is homogeneous, that is, a direct sum of isomorphic irreducible
modules. By Clifford theory, the isotypic components for a normal
subgroup form a direct-sum decomposition permuted by the group.
Thus every primitive module is quasiprimitive. All minimal
counterexamples are chosen to have least dimension over a fixed
field $\FF$, among all groups and modules satisfying the relevant
hypotheses.

\begin{lemma}\label{lem:socle}
Suppose $G=KP$ has a normal $p$-complement $K$ and $V$ is a finite
$\FF G$-module faithful on $K$. Then $V$ has a completely reducible
$\FF G$-submodule faithful on $K$.
\end{lemma}
\begin{proof}
Let $S$ be the sum of all simple $\FF G$-submodules of $V$, and let
$J=C_K(S)$. Since $J\lhd G$ has order prime to $p$, Maschke's theorem
gives a decomposition $V=C_V(J)\oplus[V,J]$ into $G$-submodules.
If $[V,J]\ne0$, it contains a simple $\FF G$-submodule, necessarily
contained in $S\le C_V(J)$, a contradiction. Thus $J$ acts trivially
on $V$, and faithfulness gives $J=1$. The submodule $S$ has the
required properties.
\end{proof}

\begin{corollary}\label{cor:single-irred}
Over any fixed field $\FF$, a smallest-dimensional counterexample to
the strict single-vector inequality is irreducible. The same holds
when the groups are restricted to those with odd-order complements.
\end{corollary}
\begin{proof}
Suppose $V=X\oplus Y$ with $X,Y$ nonzero $G$-submodules, and let
$L=C_K(X)$. Apply minimality to the faithful image of $G$ on $X$. There exists
$x\in C_X(P)$ with $|K:C_K(x)|^2\ge |K:L|$, strictly if $K>L$.
Since $V$ is faithful, the action of $L$ on $Y$ is faithful.
By Lemma~\ref{lem:socle}, $Y$ has a completely reducible
$\FF LP$-submodule faithful on $L$. The kernel of $LP$ on this submodule
intersects $L$ trivially, so the faithful quotient has normal
$p$-complement isomorphic to $L$. Minimality gives $y\in C_Y(P)$
with $|L:C_L(y)|^2\ge |L|$, strictly if $L>1$. For a trivial
complement one may choose the zero vector. Since $L\le C_K(x)$,
projection of $C_K(x+y)=C_K(x)\cap C_K(y)$ into $K/L$ gives
\[
 |K:C_K(x+y)|\ge |K:C_K(x)|\,|L:C_L(y)|.
\]
As $K>1$, at least one of the squared inequalities is strict.
Therefore $|K:C_K(x+y)|^2>|K|$.
\end{proof}

\begin{lemma}\label{lem:fixed}
Let $KR$ act linearly on a finite vector space $V$ of characteristic
$p$, where $K\lhd KR$ is a $p'$-group and $R$ is a $p$-group.
If the action of $K$ is faithful, then $C_K(C_V(R))=1$.
\end{lemma}
\begin{proof}
Let $J=C_K(C_V(R))$. Then $J$ is $R$-invariant, and Maschke's
theorem gives $V=C_V(J)\oplus[V,J]$, with both summands
$R$-invariant. If $[V,J]\ne0$, then $R$ has a nonzero fixed vector
on $[V,J]$, contradicting the definition of $J$. Thus $[V,J]=0$
and $J=1$.
\end{proof}

A minimal counterexample to \eqref{eq:B} is also irreducible.
Indeed, if $V=V_1\oplus V_2$ with both summands nonzero,
minimality applied to the faithful images on $V_1$ and $V_2$
gives $P$-fixed base pairs $(v_1,w_1)$ and $(v_2,w_2)$, respectively.
Then $(v_1+v_2,w_1+w_2)$ is a $P$-fixed base pair for $K$ on $V$.

\section{Relative colorings and primitivity}\label{sec:coloring}

A coloring of a finite set $\Omega$ is a map from $\Omega$ to a
set of colors. For a group $H$ acting on $\Omega$, it is
$H$-invariant if it is constant on the $H$-orbits, and it
\emph{distinguishes} $H$ if only the identity of $H$ preserves
every color class. For $\Delta\subseteq\Omega$, write $H_\Delta$
for its setwise stabilizer. The following result supplies the
colorings needed both for odd-order complements and for the
reduction to primitive modules.

\begin{theorem}\label{thm:relative-all-coloring}
Let $S=RQ$ be a finite solvable faithful permutation group, with
normal $p$-complement $R$ and $Q\in\Syl_p(S)$. Let $c\ge2$ be an
integer coprime to $|R|$. There is a $Q$-invariant coloring with at most
$c$ colors whose stabilizer in $R$ is trivial.
\end{theorem}

\begin{proof}
Let $\Omega$ be the set on which $S$ acts. We argue by induction on
$|\Omega|$, the case $|\Omega|=1$ being immediate.

Suppose first that $R$ is intransitive. The group $Q$ permutes the
$R$-orbits. Choose one $R$-orbit $\Delta$ from each orbit of this
action. Induction applied to the faithful image of $RQ_\Delta$ on
$\Delta$ gives a $Q_\Delta$-invariant coloring distinguishing the
image of $R$. Here $Q_\Delta$ is the setwise stabilizer of $\Delta$
in $Q$. Extend the coloring to the other $R$-orbits by the action of
$Q$; $Q_\Delta$-invariance ensures that the extension is well defined.
Every element of $R$ preserving the resulting coloring fixes every
point of $\Omega$.

Suppose $R$ is transitive and $S$ is imprimitive. Fix a nontrivial
$S$-invariant block system. There is a $Q$-fixed block $\Delta$, since
the number of blocks is prime to $p$. Let $M=R_\Delta$. Apply induction
to the faithful image of $MQ$ on $\Delta$, obtaining a $Q$-invariant
local coloring $f$ with trivial stabilizer in the image of $M$.
Identify the colors with $\mathbb Z/c\mathbb Z$. The $c$ colorings
$f+j$, $j\in\mathbb Z/c\mathbb Z$, belong to distinct $M$-orbits.
Otherwise iteration by the order of an element of $M$ carrying one
rotation to another would force a nonidentity rotation to fix an
occurring color, since $c$ is prime to $|M|$. Induction on the block
system gives a $Q$-invariant coloring of the blocks distinguishing the
image of $R$. The $M$-orbits of the rotations are $MQ$-invariant.
The action of $S$ therefore determines $c$ corresponding orbits of
colorings on every block, labeled consistently by the colors.
On each representative of a $Q$-orbit of blocks, the block stabilizer
in $Q$ has a fixed coloring in the prescribed orbit, whose size is
prime to $p$. Extending these colorings by the action of $Q$ gives
the required $Q$-invariant coloring of $\Omega$. Any element of $R$ preserving it preserves
the block labels, hence fixes every block and, by the local property,
every point.

We may now assume that $S$ is primitive of degree greater than one.
A minimal normal subgroup $A$ of $S$ is elementary abelian by solvability
and transitive by primitivity. It is regular since it is abelian and the
action is faithful. Write $A=\mathbb F_r^n$ additively. Its order divides
$|R|$, since $R$ is transitive. Also $r\ne p$ and $A\le R$.
Choose a $Q$-fixed origin by orbit counting. Then $R=A\rtimes H$,
where $H=R_0$, and the point stabilizer $HQ$ acts faithfully and
irreducibly on $A$ (an invariant proper nonzero subspace would give a
block system). Let $W=C_A(Q)$ and $d=\dim_{\mathbb F_r}W$. We distinguish
the cases $d\le c-2$ and $d\ge c-1$. The case
$|A|=2$ is immediate by assigning distinct colors to the two points.
Otherwise the sum of the elements of $A$ is zero.

Assume first that $d\le c-2$. Apply induction to the faithful action of
$HQ$ on $A\setminus\{0\}$. Let $X_i$, $1\le i\le c$, be the color
classes and let $s_i$ be their vector sums. The $s_i$ lie in $W$ and
sum to zero. The space of relations among the $c$ vectors $s_i$ has dimension
at least two, since they lie in the $d$-dimensional space $W$.
Hence there are coefficients $\lambda_i\in\mathbb F_r$, not all equal, such
that $\sum_i\lambda_i s_i=0$. Assign the origin a color $j$ such that
\[
 \sum_i\lambda_i |X_i|+\lambda_j\ne 0
 \quad\text{in }\mathbb F_r.
\]
Such a $j$ exists since the $\lambda_i$ are not all equal. If an affine
map $x\mapsto h(x)+a$ in $R$ preserves the extended coloring, then
\[
 s_i=h(s_i)+(|X_i|+\delta_{ij})a\qquad(1\le i\le c).
\]
Here $\delta_{ij}$ is one if $i=j$ and zero otherwise. Multiplying
the $i$th equation by $\lambda_i$ and summing gives $a=0$.
Now $h$ preserves
the original coloring, so $h=1$.

Assume $d\ge c-1$. Choose $0\ne w\in W$. By coprime averaging, there
is a $Q$-invariant hyperplane $U$ with $A=U\oplus\mathbb F_r w$.
To obtain it, average a linear functional taking value one on $w$ and take its kernel.
Let $J$ be the subgroup of $R$ stabilizing $U$ setwise and fixing $w$.
The group $JQ$ acts faithfully on $U$, since an affine map fixing $U$
pointwise and $w$ fixes an affine basis of $A$. It has normal
$p$-complement $J$. By induction, there is a $Q$-invariant $c$-coloring
of $U$ with trivial stabilizer in $J$. Choose a color occurring at most $|U|/c$ times, and let $T_0$
consist of the points of $U$ with any other color. Call the chosen
color the background color. Then $|T_0|\ge (1-1/c)r^{n-1}$. Give all points outside
$U$ the background color, except $w$, which receives a non-background
color. The resulting coloring is $Q$-invariant.

If $g\in R$ preserves it, $g$ preserves $T_0\cup\{w\}$. The affine
hyperplane $g(U)$ contains $|T_0|$ points of this set. If $g(U)\ne U$,
then $g(U)\cap U$ has at most $r^{n-2}$ points, so $g(U)$ contains at
most $r^{n-2}+1$ points of $T_0\cup\{w\}$. Thus, whenever
\begin{equation}\label{eq:hyperplane-density}
 (1-1/c)r^{n-1}>r^{n-2}+1,
\end{equation}
we have $g(U)=U$ and $g(w)=w$. Consequently $g\in J$ and the original
coloring on $U$ gives $g=1$.

It remains to treat the small values of $r$ and $n$ for which
\eqref{eq:hyperplane-density} may fail. For odd $r$, it holds when
$n\ge2$, apart from the possible exception $(r,n)=(3,2)$.
For $r=2$ we have $c\ge3$ and it holds for $n\ge4$.
Throughout these remaining cases, $d\ge c-1$.

If $r$ is odd and $n=1$, we have $c=2$ and $Q$ fixes $A$ pointwise.
The stabilizer in the odd-order group $R$ of the $Q$-invariant set
$\{0,w\}$ fixes both points, and hence is trivial.

If $(r,n)=(3,2)$, then $c=2$, since $3$ divides $|R|$ and $d\le2$. Here $H$ has
odd order dividing $|\GL(2,3)|=48$. It is a normal $3$-subgroup of
$HQ$, so $H=1$ by faithful irreducibility in characteristic three.
The $Q$-fixed singleton $\{0\}$ distinguishes $R=A$.

Finally suppose $r=2$ and $n=2$ or $3$. Since $c$ is odd and
$d\ge c-1$, we have $c=3$ and $d\ge2$. Coprime averaging provides a $Q$-invariant
complement to $W$ of dimension at most one, so $Q=1$. For $n=2$, the
$3'$-group $H\le\GL(2,2)$ is a $2$-group and hence trivial by
irreducibility. For $n=3$, $|H|$ divides $56$. If $H\ne1$, a minimal normal subgroup
has order seven, since $O_2(H)=1$. A generator of this subgroup acts
irreducibly and generates the field $\mathbb F_8$ in the matrix algebra.
Its normalizer is contained in $\mathbb F_8^\times\rtimes
\Gal(\mathbb F_8/\mathbb F_2)$, of order $21$. Thus $|H|=7$,
and $H$ acts regularly on the nonzero vectors. Color $0$
and one nonzero point with distinct colors and all remaining points
with the third color. Its stabilizer in $R$ is trivial. When $H=1$, a
singleton suffices. This completes the induction.
\end{proof}

The next corollary explains why the coloring theorem is useful for
the base-pair problem.
\begin{corollary}\label{cor:primitive-all-fields}
Over every finite field, a smallest-dimensional counterexample to
\eqref{eq:B} for solvable groups must be primitive.
\end{corollary}

\begin{proof}
The preliminary reductions show that $V$ is irreducible. Suppose
$V=\bigoplus_{i\in\Omega}V_i$, with $|\Omega|>1$, is a decomposition
permuted transitively by $G$. Let $G_i$ be the stabilizer of $V_i$,
$J_i$ its faithful image on $V_i$, and $H_i$ the image of
$K\cap G_i$. Then $H_i$ is a normal $p$-complement of $J_i$.
Moreover, $V_i$ is irreducible for $J_i$, since the $G$-span of a proper invariant
subspace would be a proper $G$-submodule of $V$.
By minimality there is a base pair for $H_i$ fixed by a Sylow
$p$-subgroup $Q_i$ of $J_i$.

On a given component, write such a pair as $(a,b)$ with $a\ne0$.
We may interchange the entries if necessary; if $H_i=1$, choose
any nonzero fixed vector for $a$.
The pairs $(a,b+ta)$ for $t\in\mathbb F_p$ lie in distinct $H_i$-orbits:
if an element of $H_i$ fixes $a$ and sends $b+ta$ to $b+t'a$, iteration
by its $p'$-order gives $t=t'$. Each chosen orbit is $J_i$-invariant,
since $J_i=H_iQ_i$ and its representative is fixed by $Q_i$.
Label these $p$ orbits on one component by $1,\ldots,p$.
Because the component stabilizer preserves each orbit, the
action of $G$ determines the corresponding labeled orbits on
every component.

Apply Theorem~\ref{thm:relative-all-coloring} with $c=p$ to the
faithful permutation image on $\Omega$, and assign to each component
the orbit bearing its prescribed color. For a representative $i$
of each $P$-orbit, choose a pair in the prescribed $H_i$-orbit
fixed by $P_i$, the stabilizer of $i$ in $P$. Such a pair exists since
the image of $P_i$ lies in a Sylow $p$-subgroup of $J_i$, and all
these Sylow subgroups are conjugate under $H_i$. Use the action of $P$ to choose the corresponding pairs on the
remaining components.
Let $v$ and $w$ be the sums of their first and second entries, respectively.
Then $v,w\in C_V(P)$. Their common stabilizer in $K$
preserves the coloring, so it fixes every component. Its image
in each $H_i$ fixes a base pair and is therefore trivial.
Since $V$ is faithful, the common stabilizer in $K$ is trivial.
\end{proof}

\section{Odd-order complements}\label{sec:odd}

In this section, we prove the orbit bound for odd-order complements.
We first find a regular fixed vector for an odd-order nilpotent normal
subgroup acting on a primitive module. We then combine these vectors
on a suitable subset of the primitive components.

\begin{lemma}\label{lem:local-odd-structure}
Let $J$ act faithfully and primitively on $W$ over $\FF$, and let
$B\lhd J$ be a nilpotent $p'$-group of odd order. For each Sylow
$r$-subgroup $A_r$ of $B$, the center $Z_r=Z(A_r)$ is cyclic and
$X_r=A_r/Z_r$ is elementary abelian. If nonzero, $X_r$ has a
nondegenerate alternating commutator form and is completely reducible
under $J$. Every $p$-subgroup $Q$ of $J$ fixes a nonzero vector
regular for $B$.
\end{lemma}
\begin{proof}
Since $W$ is faithful and irreducible, $O_p(J)=1$, so every abelian
normal subgroup $A$ of $J$ has order prime to $p$. By primitivity,
the restriction $W_A$ is homogeneous. Hence $\FF[A]$ is a field
and $A$ is cyclic.
Apply \cite[Lemma~2.3(i)--(iv), (vii)]{Wolf} to $A_r\lhd J$.
Since $r$ is odd, $A_r=D_rZ_r$ is a central product, where $D_r\lhd J$
has order $r$ or is extraspecial of exponent $r$. The quotient
$D_r/(D_r\cap Z_r)\cong X_r$ is a direct sum of simple $\mathbb F_r J$-modules
and has a nondegenerate commutator form when nonzero.

Let $U=Z(B)$ and $E=\FF[U]$. For each $r$, choose a maximal
$Q$-invariant totally isotropic subspace $Y_r$ of $X_r$, allowing
$Y_r=0$. Here a totally isotropic subspace is one on which the
commutator form vanishes identically.
Let $T$ be the inverse image of $\prod_rY_r$ in $B$. This abelian
group splits on $W$ over $E$, since $U$ acts by scalars and every
coset of $U$ has a representative of order dividing $\prod_r r$,
with all the corresponding roots of unity in $E$.

For a linear character $\lambda:T\to E^\times$, its weight
space consists of the vectors on which $T$ acts through $\lambda$.
We call $\lambda$ a weight if this space is nonzero. The characters of $T$ extending the scalar character
of $U$ form a set $\Lambda$ on which the dual of $T/U$ acts
regularly by multiplication. All occur, since conjugation by $B$ induces all these
translations by nondegeneracy of the commutator forms. The group $Q$
permutes $\Lambda$. If $|\Lambda|>1$, let $S$ consist of all weights except one
fixed by $Q$ (which exists since $|\Lambda|$ is prime to $p$).
Otherwise let $S=\Lambda$. Then $S$ has trivial translation stabilizer and
$|S|>|\Lambda|/2$.

For each $Q$-orbit in $S$, the sum of its weight spaces contains a
nonzero $Q$-fixed vector, necessarily nonzero in every component of
the orbit. Their sum $w$ is fixed by $Q$ and has nonzero components precisely
in the weight spaces indexed by $S$. We refer to $S$ as its support.
Now $C_B(w)$ meets $U$ trivially, so it is abelian since $B'\le U$. Its image in each $X_r$
is $Q$-invariant and totally isotropic. Since $C_B(w)$ preserves $S$,
it induces the trivial translation, so its image lies in $Y_r^\perp$.
Maximality of $Y_r$ then gives $C_B(w)\le T$. The ratios of the weights
in $S$ generate the dual of $T/U$: a coset of a proper subgroup has
at most half the weights. As all these weights are trivial on
$C_B(w)$, we obtain $C_B(w)\le U$, as required.
\end{proof}

A faithful solvable permutation group of odd order on $c\ge1$
points has order at most $2^{c-1}$. Indeed,
Theorem~\ref{thm:relative-all-coloring} with two colors and trivial
Sylow $2$-subgroup gives a regular subset. Its complement lies in a
distinct regular orbit, since interchanging the two requires even order.

\begin{lemma}\label{lem:odd-self-dual-order}
Let $J$ be a group of odd order acting faithfully and completely
reducibly on a nonzero symplectic space $Y$ over $\mathbb F_r$,
where $r$ is an odd prime, and preserving the form. Then $|Y|>2|J|$.
\end{lemma}
\begin{proof}
If $J=1$ this is clear. Otherwise $J$ is solvable by the odd order
theorem, so \cite[Theorem~1.3]{Yang12} gives two regular $J$-orbits
on $Y$. Neither contains zero, whence $|Y|>2|J|$.
\end{proof}

\begin{theorem}\label{thm:all-odd-complements}
Suppose $G=KP$ is solvable with a nontrivial normal $p$-complement
$K$ of odd order and $P\in\Syl_p(G)$. For every faithful completely
reducible $\FF G$-module $V$ some $v\in C_V(P)$ satisfies
$|K:C_K(v)|^2>|K|$. In particular this settles characteristic two.
\end{theorem}
\begin{proof}
By Corollary~\ref{cor:single-irred} assume $V$ irreducible. Choose a
$G$-invariant decomposition $V=\bigoplus_{i\in\Omega}W_i$ into as
many nonzero components as possible. Each stabilizer acts irreducibly
and primitively on its component. Let $D$ be the kernel of $K$ on
$\Omega$, and write
\[
 R=K/D,\qquad B=\Fitt(D),\qquad H=D/B.
\]
For $S\subseteq\Omega$ let $\pi_S$ denote projection of $D$ onto
its action on $\bigoplus_{i\in S}W_i$, and write $\pi_i$ for a
single component. Since $B\lhd G$, Lemma~\ref{lem:local-odd-structure}
gives a nonzero $w_i\in W_i$ fixed by the stabilizer of $i$ in $P$
and regular for $\pi_i(B)$. Choose one such vector on each representative of a $P$-orbit on
$\Omega$ and use the action of $P$ to choose the remaining vectors.

For any $P$-invariant subset $S\subseteq\Omega$, the vectors $v_S=\sum_{i\in S}w_i$ and
$v_\Omega$ are fixed by $P$. Let $R_S$ be the setwise stabilizer
of $S$ in $R$. Then
\[
 |K:C_K(v_\Omega)|\ge |B|,\qquad
 |K:C_K(v_S)|\ge |R:R_S|\,|\pi_S(B)|.
\]
Indeed $C_B(v_S)$ is the kernel of $\pi_S$ on $B$, and $C_K(v_S)$
preserves the support $S$. If $H=1$ and $R=1$, then $K=B$ and $v_\Omega$ is regular.
If $H=1$ and $R\ne1$, Theorem~\ref{thm:relative-all-coloring} with two
colors gives $S$ with $R_S=1$. Both $C_K(v_S)$ and
$C_K(v_{\Omega\setminus S})$ lie in $B$ and their intersection is
trivial, by regularity on $B$. Their orders have product at most
$|B|<|K|$, so one vector gives the strict inequality. Thus we may assume $H\ne1$.
The product of the two orbit bounds exceeds $|K|$ if we can find
a $P$-invariant subset $S$ with
\[
                      |\pi_S(B)|>|H|\,|R_S|.
\]

\emph{The action of $H$ on $B$.}
For each prime $r\mid |B|$ write $A_r\in\Syl_r(B)$,
$Z_r=Z(A_r)$ and $C_{i,r}=\pi_i(Z_r)$. Let
\[
 X_{i,r}=\pi_i(A_r)/Z(\pi_i(A_r)).
\]
The groups $C_{i,r}$ are cyclic by Lemma~\ref{lem:local-odd-structure}.
That lemma and Clifford theory give complete reducibility of
$X_{i,r}$ for $\pi_i(D)$, normal in the image of the component
stabilizer. As $B$ acts trivially, these are $H$-modules. Moreover
$A_r/Z_r$ embeds in $\bigoplus_i X_{i,r}$, since centrality in
$A_r$ is equivalent to centrality in all its images.

Let $H_0$ be the common kernel of the actions of $H$ on the groups
$C_{i,r}/C_{i,r}^r$ for all $i,r$. This subgroup is invariant under
$G$. It induces an $r$-group on $Z_r$, because the kernel of the action of
$\Aut(C_{i,r})$ on $C_{i,r}/C_{i,r}^r$ is an $r$-group and $Z_r$
embeds in the product of the $C_{i,r}$. In particular $H_0$ fixes the order-$r$
subgroup of each nontrivial $C_{i,r}$ pointwise. Thus it preserves
the commutator form on each nonzero $X_{i,r}$, since
$\pi_i(A_r')\le C_{i,r}$ has order $r$.

The actions on all $X_{i,r}$ are jointly faithful on $H_0$.
Otherwise their common kernel lifts to a normal subgroup $L>B$
of $D$. Choose $M/B\le L/B$ minimal normal in $D/B$, of order
a power of a prime $t$, and $T\in\Syl_t(M)$. For $r\ne t$,
$T$ centralizes $A_r/Z_r$ and $Z_r$, since the action on $Z_r$
is by an $r$-group. Thus $T$ centralizes $A_r$ by coprime action:
for $x\in T$ and $a\in A_r$, $a^x=az$ with $z\in Z_r$ gives
$z^{|x|}=1$, hence $z=1$. Consequently
$M=BT=T\times\prod_{r\ne t}A_r$ is nilpotent, contrary to $B=\Fitt(D)$.

\emph{Choosing the subset $S$.}
For each $r$, consider the two families of $\mathbb F_r$-modules
indexed by $i\in\Omega$:
\[
    C_{i,r}/C_{i,r}^r\quad\text{for }H,\qquad
    X_{i,r}\quad\text{for }H_0.
\]
Both families are completely reducible, the second by normality of
$H_0$ in $H$. In each family, collect the nontrivial simple
constituents having the same kernel $M$. Let $\lambda$ denote a
choice of family, prime $r$ and kernel $M$. Write $\Omega_\lambda$
for the set of indices at which this kernel occurs, and set
$s_\lambda=|H:M|$ or $|H_0:M|$, according to the family. Joint faithfulness on $H/H_0$ and on $H_0$ gives
$|H|\le\prod_\lambda s_\lambda$. Thus the number $c$ of labels
is positive.

For $i\in\Omega_\lambda$ let $Y_{i,\lambda}$ be the sum of the
simple submodules with kernel $M$. In the first family it has order
$r>2s_\lambda$, since $s_\lambda$ is an odd divisor of $r-1$.
In the second family it is nondegenerate, since dual simple modules
have the same kernel and different kernel sums are orthogonal.
Lemma~\ref{lem:odd-self-dual-order} applied to the faithful image
therefore gives $|Y_{i,\lambda}|>2s_\lambda$ in this case as well.

Conjugation by $G$ permutes the labels and their supports. Since $D$
fixes every index, the action on the distinct supports factors through
$G/D$. Let $R_0$
be the kernel of $R$ on the distinct subsets $\Omega_\lambda$.
The permutation bound gives $|R:R_0|\le2^{c-1}$. Apply Theorem~\ref{thm:relative-all-coloring} with two
colors to the group on $\Omega$ generated by $R_0$ and the image
of $P$, which normalizes $R_0$. This gives a $P$-invariant subset $S$ with trivial setwise stabilizer in
$R_0$. Enlarge $S$ by adjoining those $R_0$-orbits that are disjoint
from it. The enlarged set is still $P$-invariant and has the
same stabilizer in $R_0$. Since each $\Omega_\lambda$ is a union
of $R_0$-orbits, $S$ now meets every $\Omega_\lambda$, while
$|R_S|\le2^{c-1}$.

We estimate $|\pi_S(B)|$ using these two families of modules.
For each $r$, the group $\pi_S(A_r)/\pi_S(Z_r)$ maps onto a
submodule of $\bigoplus_{i\in S}X_{i,r}$, while $\pi_S(Z_r)$
maps onto a submodule of $\bigoplus_{i\in S}C_{i,r}/C_{i,r}^r$.
Both images are completely reducible and project onto every
corresponding coordinate. For each $\lambda$, choose
$i\in S\cap\Omega_\lambda$. The corresponding image then has
$Y_{i,\lambda}$ as a quotient. Within each family, different
$\lambda$ have distinct kernels and hence no isomorphic simple
constituents. The order of the image is therefore at least the
product of the orders of these quotients. Multiplying the bounds
for both families and all primes gives
\[
            |\pi_S(B)|>2^c\prod_\lambda s_\lambda
                     \ge 2^c|H|>|R_S|\,|H|,
\]
as desired.
\end{proof}

\section{Primitive linear groups}\label{sec:primitive}

A fixed-space argument for cyclic normal subgroups gives a faithful action of $P$
on the symplectic sections arising from the primitive structure theorem.

\begin{theorem}\label{thm:descent}
Let $V$ be a faithful $\FF G$-module, let $U\le N\le K$ be normal in $G$
with $\FF[U]$ a field, and let $R\lhd P$. Suppose $[K,R]\le N$ and every
$P$-invariant subgroup of $N$ meeting $U$ trivially is trivial. If $R=P$, then
\eqref{eq:B} holds. If $G,V$ is a counterexample of least dimension to
\eqref{eq:B}, then $R=1$.
\end{theorem}
\begin{proof}
We may assume $V\ne0$. Set $W=C_V(R)$ and $H=C_K(R)$. Then $W\ne0$,
$HP$ preserves $W$, and $H$ acts faithfully on $W$ by
Lemma~\ref{lem:fixed}. If $R=P$, the coprime base theorem
\cite[Theorem~1.1]{HP} gives $a,b\in W$ with $C_H(a)\cap C_H(b)=1$.
Otherwise, for a counterexample of least dimension with $R\ne1$,
faithfulness gives $W<V$. By Lemma~\ref{lem:socle}, $W$ has a completely reducible
$HP$-submodule on which $H$ acts faithfully. Minimality applied to
the faithful image on that submodule gives $a,b\in C_W(P)$
with the same property.

In either case take $a\ne0$. For $T=C_K(a)\cap C_K(b)$,
we have $T\cap U=1$ since $\FF[U]$ is a field. As $P$ normalizes $T$,
the hypothesis gives $T\cap N=1$. Thus $[T,R]\le T\cap N=1$,
so $T\le H$ and $T=1$.
\end{proof}

\begin{corollary}\label{cor:trivial}
Suppose $V$ is faithful and irreducible, and $U\le K$ is cyclic
and normal in $G$ with $\FF[U]$ a field. If $P$ centralizes $K/U$,
then \eqref{eq:B} holds. In a counterexample of least dimension to
\eqref{eq:B}, we have $C_P(K/U)=1$.
\end{corollary}
\begin{proof}
Apply Theorem~\ref{thm:descent} with $N=U$ and $R=C_P(K/U)$.
\end{proof}

Write $\Sp(2n,r)$ for the group preserving a nondegenerate
alternating form on $\mathbb F_r^{2n}$, and $\GSp(2n,r)$ for
the group preserving that form up to a nonzero scalar. These
scalars define the multiplier character
$\GSp(2n,r)\longrightarrow\mathbb F_r^\times$.

Suppose $V$ is faithful, irreducible and primitive. The
structure theorem \cite[Theorem~2.2]{YY} gives normal subgroups
$U\le N\le A\le G$, with $U=Z(N)$ cyclic and $N=DU$ a central
product. Here $D$ is a direct product of extraspecial groups $D_i$
of orders $r_i^{2n_i+1}$ for distinct primes $r_i$. The subgroup $N$
is contained in the Fitting subgroup, though it need not equal it.
The primary sections $D_i/Z(D_i)$ of $N/U$ have orders
$r_i^{2n_i}$. Their commutator forms are nondegenerate and
alternating. These sections are completely reducible under $G$
by part~(2) of the structure theorem. Moreover, $A=C_G(U)$, the
group $A/N$ acts faithfully on $N/U$ and embeds in
$\prod_i\Sp(2n_i,r_i)$, and $G/A$ is cyclic. Homogeneity on $U$
makes $E=\FF[U]$ a field, and $G/A$ embeds in $\Gal(E/\FF)$.
The largest normal $p$-subgroup $O_p(G)$ is trivial, since $V$
is faithful and irreducible. Thus $N\le K$ and $r_i\ne p$. Write $e=\prod_i r_i^{n_i}$.

\begin{theorem}\label{thm:symp}
With this notation, $C_P(N/U)=C_P(K/U)$. In a smallest-dimensional
counterexample to \eqref{eq:B} over $\FF$, the group $P$ embeds in
$\prod_i\GSp(2n_i,r_i)$.
\end{theorem}
\begin{proof}
Let $x\in C_P(N/U)$. Since $G/A$ is abelian and $A/N$ acts
faithfully on $N/U$, we have $[K,x]\le N$. For $kU\in K/U$,
write $(kU)^x=(kU)m$ with $m\in N/U$. The element $x$ fixes $m$,
so iteration gives $m^{|x|}=1$. Since $N/U$ has $p'$-order,
$m=1$, and $x$ centralizes $K/U$. The reverse inclusion is immediate.

A smallest-dimensional counterexample is primitive by
Corollary~\ref{cor:primitive-all-fields}, and
Corollary~\ref{cor:trivial} gives $C_P(N/U)=1$. Conjugation by $G$
preserves the commutator form on each primary section up to an
automorphism of its cyclic target of order $r_i$. Hence $G$
induces symplectic similitudes, giving the embedding.
\end{proof}

\begin{corollary}\label{cor:largep}
If $p$ does not divide $\prod_i|\GSp(2n_i,r_i)|$, then
\eqref{eq:B} holds. In particular, it holds if $e=1$ or $p>e+1$.
\end{corollary}
\begin{proof}
Under the divisibility hypothesis, $P$ centralizes $N/U$, so
Theorem~\ref{thm:symp} and Corollary~\ref{cor:trivial} apply.
Since $p\ne r_i$, any possible prime divisor $p$ of
$|\GSp(2n_i,r_i)|$ divides $r_i-1$ or one of
$r_i^{2j}-1=(r_i^j-1)(r_i^j+1)$ with $1\le j\le n_i$. Thus
$p\le r_i^{n_i}+1\le e+1$.
\end{proof}

\section{Reduction to one symplectic section}\label{sec:tensor}

Throughout this section, $p$ is odd. We first show that a minimal
counterexample cannot admit a nontrivial tensor decomposition.
This will allow us to reduce the primitive structure to a single
irreducible symplectic section and to show that it is quasiprimitive.

\subsection*{Semilinear actions}

An additive bijection $g$ of an $E$-space is semilinear over
$E/\FF$ if there is an automorphism $\sigma\in\Gal(E/\FF)$
such that $g(aw)=a^\sigma g(w)$ for $a\in E$ and $w$ in the space.
We use the following two facts about fixed vectors under such actions.

\begin{lemma}\label{lem:galois-descent}
Let $E/\FF$ be a finite field extension, and let
$\Gamma\le\Gal(E/\FF)$ act semilinearly on an $E$-space $W$, with
associated field automorphisms given by $\Gamma$. Let $E^\Gamma$
denote the fixed field of $\Gamma$. Then the natural map
\[
 E\otimes_{E^\Gamma} C_W(\Gamma)\longrightarrow W
\]
is an isomorphism. In particular,
$\dim_{E^\Gamma}C_W(\Gamma)=\dim_E W$.
\end{lemma}
\begin{proof}
Let $w_1,\ldots,w_d$ be an $E^\Gamma$-basis of
$C_W(\Gamma)$. Suppose these vectors are dependent over $E$.
Choose a dependence involving as few vectors as possible and
normalize one coefficient to one. Applying any $\gamma\in\Gamma$
and subtracting the original relation produces a relation involving
fewer vectors, so all coefficients must be fixed by $\Gamma$.
This contradicts independence over $E^\Gamma$.

If the $E$-span of the $w_i$ were proper, a nonzero $E$-linear
functional $f$ annihilating it would satisfy
\[
 0=f\left(\sum_{\gamma\in\Gamma}(aw)^\gamma\right)
   =\sum_{\gamma\in\Gamma}a^\gamma f(w^\gamma)
 \qquad(a\in E,\ w\in W).
\]
Independence of distinct field automorphisms forces $f=0$, a
contradiction. Thus the fixed vectors span $W$ over $E$.
\end{proof}

\begin{lemma}\label{lem:semilinear-completion}
Let $E/\FF$ be a finite field extension. Suppose $HP$ acts
semilinearly on an $E$-space $W$, with field automorphisms in
$\Gal(E/\FF)$, where $H\lhd HP$ is a $p'$-group and $P$ is a
$p$-group. Let $H_0$ be the subgroup of $H$ acting $E$-linearly.
If $0\ne v\in C_W(HP)$ and $z\in W$ satisfy
\[
 z+Ev\in C_{W/Ev}(P),\qquad C_{H_0}(z)=1,
\]
then $H$ has a regular vector in $C_W(P)$.
\end{lemma}
\begin{proof}
The averaging projection $\pi=|H_0|^{-1}\sum_{h\in H_0}h$
is $E$-linear and commutes with $HP$, since $H_0$ is normal in $HP$
and $|H_0|^{-1}$ belongs to the prime field. Let $E^P$ be the fixed
field of the automorphisms induced by $P$, and choose
$\alpha$ with $E^P=\FF(\alpha)$. Consider
\[
 w=(1-\pi)z+\alpha v.
\]
For $q\in P$, the difference $z^q-z$ lies in $Ev$, which
$1-\pi$ annihilates. Thus $w\in C_W(P)$ and $\pi(w)=\alpha v$.
If $h\in H$ fixes $w$, its field automorphism fixes $\alpha$.
This automorphism has $p'$-order and belongs to the $p$-group
$\Gal(E/E^P)$, so it is trivial. Hence $h\in H_0$.
Since $H_0$ fixes $\pi(z)$ and $v$, the element $h$ fixes $z$,
and therefore $h=1$.
\end{proof}

\subsection*{Tensor decompositions}

\begin{lemma}\label{lem:tensor-reduction}
Let $G,V$ be a counterexample of least dimension to \eqref{eq:B}
over $\FF$. There is no tensor decomposition
$V=\bigotimes_{i\in I}W_i$ over a finite extension $E/\FF$, with
$|I|\ge2$ and $\dim_E W_i\ge2$, on which $G$ acts by permuting
the factors and applying semilinear factor maps with a common
automorphism of $E/\FF$.
\end{lemma}
\begin{proof}
Suppose such a decomposition exists. Let $\widetilde G$ be the
inverse image of $G$ in the group whose elements are permutations
of the factors together with semilinear maps between the
corresponding factors, all inducing the same field automorphism. Its kernel consists of scalar tuples with
product one. Indeed, a tuple acting trivially on $V$ fixes each
factor matrix algebra and induces the identity on $E$. Equality
of nonzero pure tensors then forces each factor map to be scalar,
with product one. Thus the kernel has $p'$-order, $\widetilde G$
is solvable, and the inverse image $\widetilde K$ of $K$ is its
normal $p$-complement. Choose a Sylow $p$-subgroup
$\widetilde P$ mapping isomorphically onto $P$.

For $i\in I$, let $G_i,K_i,Q_i$ be the images on $W_i$ of the
stabilizers of $i$ in $\widetilde G,\widetilde K,\widetilde P$,
respectively. The group $G_i$ has normal $p$-complement $K_i$,
which contains the $E$-scalars. Since $\dim_{\FF} W_i<\dim_{\FF} V$,
Lemma~\ref{lem:socle} and minimality, applied with a Sylow
$p$-subgroup of $G_i$ containing $Q_i$, give a $Q_i$-fixed pair
$a_i,b_i$ with $a_i\ne0$ and
$C_{K_i}(a_i)\cap C_{K_i}(b_i)=1$.
Choose the pairs first on representatives of the $\widetilde P$-orbits
and extend the choices by the action of $\widetilde P$.

Let $v=\bigotimes_i a_i\in C_V(P)$ and $H=C_K(v)$, and let
$H_0$ be its $E$-linear subgroup. Then $H_0\lhd HP$.
Write $x_i(w)$ for the tensor obtained from $v$ by replacing $a_i$
by $w$. Each $g\in HP$ induces semilinear
maps $g_i:W_i\to W_{g(i)}$ by
\[
             g x_i(w)=x_{g(i)}(g_i(w)).
\]
In particular $g_i(a_i)=a_{g(i)}$. The maps respect composition
and together induce $g$ on $V$: normalizing any lift at the $a_i$
changes its factors by scalars of product one. Let $(H_0)_i$
denote the stabilizer of $i$ in $H_0$, and let $L_i\le K_i$
be its image on $W_i$ under these maps. Then $L_i$ is a $p'$-group
fixing $a_i$, and $g_iL_i g_i^{-1}=L_{g(i)}$.

Let $J=\{i\in I:L_i\ne1\}$. For $i\in J$, write
\[
 W_i=C_{W_i}(L_i)\oplus M_i,\qquad M_i=[W_i,L_i],
\]
and let $m_i$ be the projection of $b_i$ onto $M_i$. Since
$C_{L_i}(b_i)=1$, the vector $m_i$ is nonzero and regular for $L_i$.
The decompositions are preserved by $HP$, and the $m_i$ are
$P$-equivariant.

By Theorem~\ref{thm:relative-all-coloring} applied to the permutation
image of $H_0P$ on $I$, choose a $P$-invariant coloring
$c_i\in\mathbb F_p$ distinguishing the image of $H_0$.
For each $H_0P$-orbit in $I\setminus J$ choose a representative $j$.
Since $L_j=1$, the action of $(H_0P)_j$ on $W_j/Ea_j$ factors
through the $p$-group $(H_0P)_j/(H_0)_j$. This nonzero space in
characteristic $p$ therefore contains a nonzero fixed coset.
Extending the choices by the action of $H_0P$ gives nonzero
cosets $u_i+Ea_i$ for $i\notin J$, permuted by $H_0P$ according
to its action on the indices.

We construct a vector whose coset modulo $Ev$ has trivial
stabilizer in $H_0$. For $S\subseteq J$, let $x_S$ be the tensor
obtained from $v$ by replacing $a_i$ by $m_i$ for each $i\in S$.
If $|J|\ge3$, let
\[
 y=\sum_{i\in J}x_{\{i\}}+\sum_{i\in J}c_i x_{J\setminus\{i\}}.
\]
If $|J|\le1$, take $y=\sum_{i\in J}x_{\{i\}}$. If $J=\{i,j\}$,
then $P$ fixes both indices since $p$ is odd; take $y=x_{\{i\}}+x_J$.
In all cases
\[
 z=y+\sum_{i\notin J}c_i x_i(u_i)
 \qquad\text{satisfies}\qquad z+Ev\in C_{V/Ev}(P).
\]

Choose a complement to $Ea_i$ in each $W_i$, containing $M_i$
when $i\in J$. Expanding the tensor product of these direct sums
gives a direct-sum decomposition indexed by the subsets of $I$,
with $Ev$ corresponding to the empty subset. Thus we can compare
the indicated nonempty components modulo $Ev$. Suppose $h\in H_0$ fixes $z+Ev$.
For $i\notin J$, equivariance of the nonzero classes gives
$c_{h(i)}=c_i$. For $|J|\ne2$, the singleton components on $J$
give $h_i(m_i)=m_{h(i)}$. If $|J|\ge3$, comparison of the components
indexed by $J\setminus\{i\}$ then gives $c_{h(i)}=c_i$.
If $J=\{i,j\}$, the singleton component forces $h$ to fix both
indices and $m_i$, and the component indexed by $J$ forces it to fix $m_j$.
Thus $h$ preserves the coloring and fixes every index. Its factor
maps are trivial by regularity on $J$ and by $L_i=1$ elsewhere.
Hence $C_{H_0}(z+Ev)=1$, so $C_{H_0}(z)=1$.
Lemma~\ref{lem:semilinear-completion} gives a $P$-fixed vector
regular for $H=C_K(v)$. Together with $v$, it gives the
required base pair, a contradiction.
\end{proof}

\subsection*{The symplectic section}

\begin{theorem}\label{thm:single-symplectic-section}
Let $G,V$ be a counterexample of least dimension to \eqref{eq:B}
over $\FF$. With the primitive structure notation of
Section~\ref{sec:primitive}, write $U\le N\le A\le G$
and $E=\FF[U]$. For each nontrivial primary section of $N/U$, let
$N_i$ be the corresponding Sylow $r_i$-subgroup of $N$, and set
$U_i=N_i\cap U$ and $X_i=N_i/U_i$. Write $|X_i|=e_i^2$ and
$e=\prod_i e_i$. Then there is exactly one such section $X=N/U$,
of order $r^{2m}$ for a prime $r\ne p$, and
\[
 \dim_E V=e=r^m,\qquad X\text{ is an irreducible }\mathbb F_rG
 \text{-module}.
\]
In particular $V$ is absolutely irreducible for $N$ over $E$.
Moreover, $X$ has no orthogonal decomposition into two or more
nonzero nondegenerate subspaces permuted by $G$.
\end{theorem}
\begin{proof}
By Corollaries~\ref{cor:primitive-all-fields} and~\ref{cor:largep},
$V$ is primitive and $e>1$. As in Section~\ref{sec:primitive}, $G$
acts by similitudes on each completely reducible section $X_i$.

Decompose each $X_i$ orthogonally into nonzero nondegenerate
summands permuted by $G$, allowing the single summand $X_i$.
For each summand $Y\le X_i$ let $D_Y$ be its inverse image in $N_i$.
Representatives of $D_Y/U_i$ span $\mathcal A_Y=E[D_Y]$ since
$U_i$ acts by scalars. Under conjugation by $D_Y$ they afford
distinct linear characters by nondegeneracy of the commutator
pairing. Thus they form a basis and only the identity coset
contributes to the center. By Maschke's theorem and Wedderburn's
theorem over finite fields,
\[
 \mathcal A_Y\cong\operatorname{Mat}_{\sqrt{|Y|}}(E).
\]
These algebras commute by orthogonality and nilpotence of $N$.
Their tensor product maps onto $E[N]$ by multiplication and is
simple, so $E[N]\cong\operatorname{Mat}_e(E)$. Hence for some
positive integer $b$, the multiplicity of its simple module,
\[
 V\cong\left(\bigotimes_Y E^{\sqrt{|Y|}}\right)\otimes_E E^b.
\]
Here $G$ permutes the factor algebras $\mathcal A_Y$ and normalizes
their common centralizer, the full matrix algebra on $E^b$.
After identifying the permuted factors and composing with the
inverse field automorphism, the induced automorphism of each
matrix algebra is $E$-linear, and hence is inner by
Skolem--Noether. The corresponding
factor maps determine the operator up to a scalar, since the
algebras together generate $\operatorname{End}_E(V)$.
Thus Lemma~\ref{lem:tensor-reduction} applies if there are two
factors of dimension greater than one. Consequently $b=1$,
$E[N]=\operatorname{End}_E(V)$ and there is just one summand
$X=N/U$ in every such decomposition.

If $X$ is reducible, choose a proper simple submodule $Y$.
The radical $Y\cap Y^\perp$ is $G$-invariant, so $Y$ is totally
isotropic,
as otherwise $X=Y\perp Y^\perp$. Its inverse image $B$ in $N$
is abelian and normal in $G$. By primitivity $V$ is homogeneous
on $B$, so $E'=\FF[B]$ is a field and $B$ is cyclic. Hence
$Y=B/U$ is a line. By complete reducibility $Y^\perp$ has a
$G$-invariant complement $Z$ of dimension one. Now $Y+Z$ is
nondegenerate, forcing $X=Y+Z$. Thus $m=1$ and $\dim_E V=r$.
Since $B>U=Z(N)$, some element of $B$ is not an $E$-scalar.
Hence $E'>E$ and $\dim_{E'}V=1$. The group $G$ normalizes $E'$.
For $0\ne v\in C_V(P)$ the $E'$-linear subgroup of $H=C_K(v)$
is trivial. Lemma~\ref{lem:semilinear-completion} over $E'$ with
$z=0$ supplies a second $P$-fixed vector regular for $H$, a
contradiction.
\end{proof}

For the remainder of the paper, retain the smallest-dimensional
counterexample and the notation of
Theorem~\ref{thm:single-symplectic-section}. Write $L=G/C_G(X)$
for the faithful image of $G$ on $X$.

\begin{lemma}\label{lem:proper-fixed-descent}
Suppose $1\ne R\lhd P$, the image of $R$ in $L$ centralizes the
image of $K$, and $X$ has no nonzero $P$-invariant totally isotropic
subspace. Then \eqref{eq:B} holds.
\end{lemma}
\begin{proof}
Since $G/A$ is abelian, $[K,R]\le K\cap A$. By the commutation
hypothesis and faithfulness of $A/N$ on $X$, we have $[K,R]\le N$.
Every $P$-invariant subgroup of $N$ meeting $U$ trivially embeds in $X$
as a $P$-invariant totally isotropic subspace, since its commutators
lie in $U$. Thus it is trivial. Theorem~\ref{thm:descent} gives the
required contradiction to minimality.
\end{proof}

\subsection*{Quasiprimitivity}

\begin{lemma}\label{lem:two-lagrangians}
Suppose $X=Y\oplus Z$, where $Y,Z$ are
Lagrangian subspaces (totally isotropic of dimension $m$) and
$G$ permutes $\{Y,Z\}$. Then
\eqref{eq:B} holds.
\end{lemma}
\begin{proof}
The common stabilizer $G_0$ of $Y,Z$ has index two by irreducibility
of $X$, so $P\le G_0$. Let $B_Y,B_Z$ be their abelian inverse images
in $N$. For $S=Y,Z$, the map
\[
 \theta_S:S\longrightarrow E^\times/(E^\times)^r,\qquad
 xU\longmapsto x^r(E^\times)^r
\]
is well defined and $\mathbb F_r$-linear since $B_S$ is abelian
and $U\le E^\times$. The map from $X=Y\oplus Z$ given by
$\theta_Y+\theta_Z$ (using additive notation on the target)
is $G$-equivariant,
with $G$ acting on the target by field automorphisms. As $X$ is
irreducible of dimension $2m\ge2$ and the target has dimension at
most one over $\mathbb F_r$, this map is zero. Thus for $x$ in either
lift, $t^r-x^r$ splits with distinct roots over $E$, which contains
the order-$r$ scalar subgroup $[N,N]$. Both lifts are diagonalizable
over $E$.

The perfect commutator pairing between $Y$ and $Z$ shows that
conjugation by $B_Z$ multiplies any $B_Y$-weight by all $e$
characters of $Y$. Since $\dim_E V=e$, these weight spaces
are lines permuted transitively by $B_Z$. The same holds with
$Y,Z$ interchanged. The $e(|E|-1)$ nonzero vectors on the $B_Z$
weight lines form a $P$-invariant set of $p'$-size. Choose a
$P$-fixed vector $a$ there. Its components $a_\omega$ on the
$B_Y$ weight lines are all nonzero, since $B_Z$ preserves $Ea$
and permutes these lines transitively.

An element interchanging $Y,Z$ sends $a$ into a single $B_Y$
weight line. Since $a$ has nonzero components on all of these
lines and $e>1$, such an element cannot fix $a$.
Hence $H=C_K(a)\le G_0$, and $HP$ permutes the
basis $(a_\omega)$ by uniqueness of the components of $a$. By Theorem~\ref{thm:relative-all-coloring}
choose a $P$-invariant coloring $c_\omega\in\mathbb F_p$
distinguishing the permutation image of $H$. Then
$z=\sum_\omega c_\omega a_\omega$ is fixed by $P$. Every
$E$-linear element of $H$ fixing $z$ preserves the coloring
and hence fixes the basis pointwise. Lemma~\ref{lem:semilinear-completion}
with $v=a$ now gives the required second vector.
\end{proof}

\begin{corollary}\label{cor:quasiprimitive-section}
The module $X$ is quasiprimitive for $L$.
\end{corollary}
\begin{proof}
Let $J\lhd L$. By Clifford's theorem $X_J$ is semisimple and
$L$ permutes its isotypic components. By Schur's lemma the form
pairs a component of type $D$ only with that of type
$D^*\otimes\mu$, where $\mu$ is the multiplier character on $J$.
This involution on types commutes with $L$ since $\mu$ extends to
$L$. Its orbits give mutually orthogonal nondegenerate summands,
so Theorem~\ref{thm:single-symplectic-section} leaves a single
orbit. Two distinct components would then be complementary
Lagrangians permuted by $L$, contrary to
Lemma~\ref{lem:two-lagrangians}. Thus $X_J$ is homogeneous.
\end{proof}

\section{Common stabilizers in the fixed space}\label{sec:counting}\label{sec:fixed-counts}

Let $p$ be odd and $G,V$ a counterexample of least dimension to
\eqref{eq:B}. By Theorems~\ref{thm:symp} and~\ref{thm:single-symplectic-section}
and Corollary~\ref{cor:quasiprimitive-section}, $X=N/U$ is irreducible
and quasiprimitive, $|X|=r^{2m}$, $\dim_E V=e=r^m$, and $P$ embeds
in the image $L$ of $G$ on $X$. Let $E_0=E^P$ be the fixed field
of the automorphisms induced by $P$, and write
\[
 Q=|E_0|=p^a,\quad C=C_V(P),\quad P_0=C_P(U),\quad s=|P_0|,
\]
where $a\ge1$. The group $P_0$ is the kernel of the action of
$P$ on $E$, and $C$ is a vector space over $E_0$.
All codimensions in $C$ below are over $E_0$.
For a positive integer $n$ write $n_p,n_{p'}$ for its $p$- and
$p'$-parts. We have $C\ne0$ and $P\ne1$ (otherwise use \cite[Theorem~1.1]{HP}). By Lemma~\ref{lem:semilinear-completion},
it suffices to find $v,w\in C$ with $v\ne0$ and
$C_{K\cap A}(v)\cap C_{K\cap A}(w)=1$: apply that lemma to
$H=C_K(v)$, normalized by $P$, and $z=w$.

\begin{lemma}\label{lem:relative-rank}
For $B\le K\cap A$, let $J=\langle B^P\rangle$ be the subgroup
generated by the $P$-conjugates of $B$. Then
\[
 \operatorname{codim}_C(C\cap C_V(B))
 \ge\left\lceil\frac{\dim_E [V,J]}s\right\rceil
 \ge\left\lceil\frac{\dim_E [V,B]}s\right\rceil.
\]
For $B=\langle g\rangle$, $\dim_E[V,B]=\operatorname{rank}_E(g-1)$.
This rank is at least $e(r-1)/r$ for $g\in N\setminus U$ and at
least $e(r-1)/(2r)$ for $g\in(K\cap A)\setminus N$.
\end{lemma}
\begin{proof}
For each $P$-invariant $E$-subspace $Z$, Lemma~\ref{lem:galois-descent}
applied to $P/P_0$ on $C_Z(P_0)$ gives
\[
 \dim_{E_0}C_Z(P)=\dim_E C_Z(P_0)\ge\dim_E Z/s.
\]
The equality uses the fact that $P_0$ is the kernel on $E$.
For the inequality, induct on $s$: if $P_0\ne1$, a central
element of order $p$ has Jordan blocks of size at most $p$,
so its fixed space has dimension at least $\dim_E Z/p$.
Apply induction to the action of the quotient on that fixed
space. Now take $Y=[V,J]$. Averaging over $J$ gives $V=C_V(J)\oplus Y$
and $C\cap C_V(B)=C\cap C_V(J)$, since $P$ fixes $C$ pointwise.
Thus $C=(C\cap C_V(B))\oplus C_Y(P)$ and $[V,B]\le Y$.

For $g\in N\setminus U$, conjugation in $N$ multiplies $g$ by all
$r$th roots of unity, by nondegeneracy of the commutator pairing.
Thus $r\dim_E C_V(g)\le e$. For $g\notin N$, faithfulness of $A/N$
on $X$ gives $x\in N$ with $[g,x]\notin U$, and
$\operatorname{rank}_E([g,x]-1)\le2\operatorname{rank}_E(g-1)$.
\end{proof}

Write $c=\lceil e(r-1)/(2rs)\rceil$.

\begin{lemma}\label{lem:conditional-semilinear}
If $r$ is odd, or if $r=2$ and $Q^{\lceil e/(2s)\rceil}\ge10$, there exists
$0\ne v\in C$ with $C_N(v)=1$.
\end{lemma}
\begin{proof}
For odd $r$, apply Lemma~\ref{lem:local-odd-structure} to $O_r(N)$,
since the other Sylow subgroups of $N$ act by scalars.

Let $r=2$. Define $q:X\to E^*/(E^*)^2\cong\mathbb F_2$ by
$q(xU)=x^2(E^*)^2$ for $x\in N$. It is well defined, $P$-invariant and linear on
isotropic subspaces. Choose $Y$ of maximum dimension $d$ among
$P$-invariant totally isotropic subspaces in $\ker q$.
For $0\ne v\in C$, the stabilizer $C_N(v)$ embeds in $X$ as such a
subspace, so $d=0$ is immediate. If $d\ge2$, the abelian inverse image
of $Y$ splits over $E$ since $q(Y)=0$.
The weight-support argument of Lemma~\ref{lem:local-odd-structure}
applies: choose a $P$-fixed weight among the $2^d$ weights
and a $P$-fixed vector whose support consists of all the other
weights. The stabilizer image is orthogonal
to $Y$, so adjoining it to $Y$ preserves both isotropy and vanishing of $q$.
Maximality and the weight ratios give $C_N(v)=1$.

If $d=1$, every nontrivial stabilizer image is a line in $C_X(P)$.
Distinct nonzero vectors of $C_X(P)$ on which $q$ vanishes are pairwise
nonorthogonal, by maximality. The fixed space is nondegenerate, of dimension at most four, since
on an isotropic $3$-space therein $q$ would have a kernel of dimension
at least two. There are
at most five such vectors, since six would have a nonsingular Gram
matrix (zeros on the diagonal and ones elsewhere). Each has at most
two involutions in $N$ lying above it. By
Lemma~\ref{lem:relative-rank}, each such involution has rank at
least $e/2$ and fixes strictly fewer than a proportion
$Q^{-\lceil e/(2s)\rceil}$ of the nonzero vectors of $C$.
There are at most ten involutions to consider, so the union
of their fixed spaces omits a nonzero vector of $C$.
\end{proof}

For such $v$, the $P$-invariant group $H=C_{K\cap A}(v)$ embeds
in $L$. Suppose at most $Q^c$ prime-order subgroups of $H$ suffice
so that every nontrivial $P$-invariant subgroup of $H$ contains one.
By Lemma~\ref{lem:relative-rank}, each fixes fewer than a proportion
$Q^{-c}$ of nonzero vectors in $C$. The union of these fixed spaces omits a nonzero vector $w\in C$.
Since $C_H(w)$ is $P$-invariant, it must be trivial. Taking all prime-order subgroups
shows that, for $M_N\ge|K\cap A:N|$, it suffices that
\begin{equation}\label{eq:relative-simple}
 (r\text{ odd or }10\le Q^c)\quad\text{and}\quad M_N\le Q^c.
\end{equation}

\section{Excluding the remaining cases}\label{sec:finite}\label{sec:finite-reduction}

Applying
\cite[Theorem~2.2]{YY} to the quasiprimitive group $L$ on $X$ gives
\[
 U_1\le N_1\le A_1\le L,\qquad
 D=\mathbb F_r[U_1],\qquad l=[D:\mathbb F_r],\qquad
 f^2=|N_1:U_1|.
\]
Here $D$ is a field, $U_1$ acts by $D$-scalars, and $lf$ divides
$2m$. Also $(f,r)=1$, $A_1=C_L(U_1)$ and $L/A_1$ embeds in
$\Gal(D/\mathbb F_r)$. For each prime power $q^k\parallel f$ (that is, $q^k\mid f$
but $q^{k+1}\nmid f$), let $J_q$
be the image of $A_1/N_1$ on the section of order $q^{2k}$.
These actions of $A_1/N_1$ are jointly faithful and each
$J_q\le\Sp(2k,q)$ acts completely reducibly.
If $f=1$, then $A_1=N_1=U_1$. Choose $gU_1$ generating $L/U_1$
of order $t$, inducing the automorphism $\sigma$ of $D$.
Writing $D^\sigma$ for the fixed field of $\sigma$, we have
$g^t\in(D^\sigma)^\times$. Surjectivity of the norm from $D$ to
$D^\sigma$ gives a scalar multiple of $g$ of order $t$. Lemma~\ref{lem:galois-descent} gives an $L$-invariant
$D$-line, so $l=2m$.

The following restrictions on $U_1$ will be used to bound $e$
when $f>1$.

\begin{lemma}\label{lem:second-adjoint}
Either $l=1$ or $l$ is even. Define
\[
 T_U=\begin{cases}
 r-1,&l=1,\\
 (r-1)(r^{l/2}+1),&l\text{ even}.
 \end{cases}
\]
Then $|U_1|$ divides $T_U$. Each prime divisor $q$ of $f$ divides $T_U$, and if $q$ is odd, then
$l$ is even and $q\mid r^{l/2}+1$. If $p\mid f$, then $J_p=1$.
\end{lemma}
\begin{proof}
Let $\mu:L\to\mathbb F_r^*$ be the multiplier character.
The adjoint $*$ with respect to the alternating form on $X$
preserves $D$, since for $z\in U_1$ we have
$z^*=\mu(z)z^{-1}$. Since $D$ is commutative,
the restriction of $*$ to $D$ is an automorphism of order dividing two.
If it is trivial, $z^2\in\mathbb F_r$ for $z\in U_1$, so $l\le2$
and $|U_1|\mid T_U$ follows from $U_1\le D^\times$.
Otherwise $l$ is even and $z^{r^{l/2}+1}\in\mathbb F_r^*$, giving
the claimed bound.

The commutator subgroup of a primary extraspecial factor has order
$q$ and lies in $U_1$. Since the multiplier is a character, its
generator is an isometry. For odd $q$, this scalar is not equal to
its inverse, so adjunction is nontrivial and $q\mid r^{l/2}+1$.

Finally the Sylow $p$-subgroup of $N_1$ is normal in $L$ and
centralizes the normal $p$-complement of $L$. The latter therefore
acts trivially on the $p$-primary section of $N_1/U_1$. Its image
under $A_1$ is a $p$-group, and the section is completely reducible
in characteristic $p$ by \cite[Theorem~2.2(2)]{YY} and restriction
to a normal subgroup. Consequently $J_p=1$.
\end{proof}

\begin{lemma}\label{lem:cutoff16}
If $f>1$, then $e<2^{16}$.
\end{lemma}
\begin{proof}
Let $R$ be the subgroup of $P_0$ mapping into $U_1$.
For $q^k\parallel f$ with $q\ne p$, let $\delta_q$ be the order
of $q^2$ modulo $p$, and let $j_q=\lfloor k/\delta_q\rfloor$.
The symplectic order formula and the
odd-prime valuation identity give
\[
 |J_q|_p\le(q^{\delta_q}+1)^{j_q}(j_q!)_p
 \le q^{5k/2},
\]
since $(j_q!)_p\le3^{j_q/2}$ and $(y+1)\sqrt3\le y^{5/2}$
for $y\ge2$. If $p\mid f$, then $J_p=1$ by Lemma~\ref{lem:second-adjoint}.
Since $|N_1:U_1|_p=f_p^2\le f_p^{5/2}$, we have $s\le l_p f^{5/2}|R|$.

Suppose $x=\log_2 e\ge16$. Since $3^{12}>2^{19}$, we have
$m\le12x/19$ for odd $r$. If $l=1$, then $r$ is odd, $R=1$ and
$f$ is a power of two. Thus $s\le f^{5/2}\le4\sqrt e$:
for $x\le24$ we have $f\le16$, and for $x\ge24$ use
$f\le24x/19$ and the decreasing ratio $(24x/19)^{5/2}/2^{x/2}$.
For the remaining case $l=2t$, if $R\ne1$ we have $|R|\mid r^t+1$
by adjunction on $D$. Let $a=t_p$ and $y=r^{t/a}$. The valuation
identity gives $l_p|R|\le a^2(y+1)_p\le3(y^a+1)$, since
$a^2\le2^a+1$ for odd $a$ and $(y^a+1)/(y+1)$ increases for $y\ge2$.
For odd $r$ we have the stronger bound $l_p|R|\le(r^t+1)/2$:
$(y+1)_p\le(y+1)/2$ and $a^2\le(y^a+1)/(y+1)$, as $y\ge3$
(and $y\ge5$ if $a=3$, since $r\ne p$). The latter inequality
follows for odd $a\ge5$ from $(y^a+1)/(y+1)\ge3^a/4\ge a^2$.
Both bounds also hold when $R=1$.

If $r=2$, then $f$ is odd and each $q\ge3$, so the preceding
symplectic estimate improves to $|J_q|_p\le q^{2k}$, since
$(y+1)\sqrt3\le y^2$ for $y\ge3$. As $tf\le m\le x$, we obtain
\[
 s\le\begin{cases}
 3f^2(2^{x/f}+1),&r=2,\\
 \tfrac12 f^{5/2}(2^{x/f}+1),&r\text{ odd}.
 \end{cases}
\]
For $r=2$, the odd integer $f>1$ divides $m$, so $x=m\ne16$ and $x\ge17$.
If $t=1$, then $l_p|R|\le3$ and $s\le3x^2$; otherwise $f\le x/2$.
For odd $r$ we have $f\le12x/19$. By convexity in $\log f$, the
maxima of the displayed bounds occur at the endpoints of $[3,x/2]$
and $[2,12x/19]$, respectively. At $x=17$ in the binary case and
$x=16$ in the odd case, all these bounds (including $3x^2$)
are at most $4\sqrt e$, and their ratios to $\sqrt e$ decrease
thereafter. Thus $s\le4\sqrt e$ in every case.

Apply \cite[Theorem~3.1(a)]{Wolf} to each completely reducible
secondary module to obtain $|J_q|\le q^{9k/2}$. The isometry
subgroup of $L$ has order at most $2f^{13/2}$ if $l=1$, and
$2t(r^t+1)f^{13/2}$ if $l=2t$, by intersecting it with the series
$U_1\le N_1\le A_1\le L$ and using the adjoint on $U_1$.
The first bound is at most $2(24x/19)^{13/2}$. The second is at most
$2xf^{11/2}(2^{x/f}+1)$, whose maximum on $[2,x]$ occurs at an
endpoint by convexity in $\log f$. The three resulting bounds
$2(24x/19)^{13/2}$, $2x\,2^{11/2}(2^{x/2}+1)$ and $6x^{13/2}$
are at most $2^{2x}$ at $x=16$, and their ratios to $2^{2x}$
decrease thereafter. Hence $|K\cap A:N|\le e^2$.
Since $c\ge\sqrt e/16$ if $r=2$ and $c\ge\sqrt e/12$ otherwise,
we have $Q^c\ge 2^{2x}=e^2$ (the inequality holds at $x=17,16$, respectively,
and $2^{x/2}/x$ is increasing thereafter). In particular $Q^c>10$,
so \eqref{eq:relative-simple} gives a contradiction.
\end{proof}

\begin{lemma}\label{lem:small-binary-section-p-group}
Let $J\le\Sp(2k,2)$ be solvable with a normal $p$-complement
and a completely reducible natural module. Suppose $p\mid |J|$.
If $(k,p)\in\{(1,3),(2,3),(2,5),(3,7)\}$, then $J$ is a $p$-group.
\end{lemma}
\begin{proof}
A minimal normal subgroup $B$ contained in a nontrivial normal
$p$-complement is elementary abelian of odd order, since $O_2(J)=1$.
For $k=1$ no such $B$ exists. An order-five element in $\Sp(4,2)$
generates $\mathbb F_{16}$ with adjoint $z\mapsto z^4$, so its
symplectic centralizer has order five. If $(k,p)=(2,3)$, then
$|B|=5$ and an order-three element centralizes $B$, a contradiction.

For $p=5,7$, an element $x\in J$ of order $p$ fixes each $B$-weight
space over an algebraic closure since $p>2k$, so centralizes $B$.
For $p=7$, self-duality gives two distinct dual constituents of dimension
three; the linear centralizer of $x$ has order $49$. Thus in both cases
$C_J(x)$ is a $p$-group containing $B$, a contradiction.
\end{proof}

For an integer $z>1$ prime to $r$, let
$\nu_r(z)$ be the multiplicative order of $r$ modulo $z$, and
set $\nu_r(1)=1$. Let $R_1\in\Syl_p(U_1)$ and write
\[
 u=|U_1|,\qquad b=u_p,\qquad h=\nu_r(b)=[\mathbb F_r[R_1]:\mathbb F_r].
\]

\begin{theorem}\label{thm:finite-list}\label{lem:scalar-order-refinement}
There is no counterexample of least dimension to \eqref{eq:B}.
\end{theorem}
\begin{proof}
\emph{Restrictions on the scalar subgroup.}
By Lemma~\ref{lem:second-adjoint}, $u\mid T_U$, with every prime
dividing $f$ dividing $u$. Also $\nu_r(u)=l$. If $h=2m$, the normal $p$-subgroup $R_1$ of $L$
centralizes the image of $K$ and acts irreducibly on $X$, contrary to
Lemma~\ref{lem:proper-fixed-descent}.

Suppose $f=1$, $h>1$, and $j=2m/h$ is a power of $p$ with $bj\mid s$.
Let $R\le P$ correspond to $R_1$. Since $P/R$ embeds in
$\Gal(D/\mathbb F_r)$ and $bj\mid |P|$, choose $x\in P$ inducing
an automorphism of $D$ of order $j$. It fixes $D_R=\mathbb F_r[R_1]$
and $x^j$ acts as a scalar $\alpha\in D_R$. On the $D$-line $X$,
$1,x,\ldots,x^{j-1}$ are independent over $D$ by the independence
of distinct field automorphisms. Thus the minimal polynomial over
$D_R$ is $t^j-\alpha$, squarefree of degree $\dim_{D_R}X=j$,
and $X$ is multiplicity-free for the abelian $p$-group $R\langle x\rangle$.
Since $h>1$ and $b\mid T_U$, we have $p\nmid r-1$ and $r$ has even
order modulo $p$. Hence $R\langle x\rangle$ acts by isometries,
and all its simple modules over $\mathbb F_r$ are self-dual, since
$-1$ is a power of $r$ modulo every power of $p$. Every subspace
invariant under $R\langle x\rangle$ is therefore nondegenerate.
In particular $X$ has no nonzero $P$-invariant totally isotropic
subspace. Apply Lemma~\ref{lem:proper-fixed-descent} to $R$,
whose image $R_1$ is normal in $L$ and centralizes the image of $K$.

If $u$ and $f$ are both powers of $p$ (including one), then $N_1$
is a normal $p$-group. The normal $p$-complement of $L$ centralizes
$N_1$, and $C_L(N_1)\le N_1$ since $A_1/N_1$ acts faithfully on
$N_1/U_1$. Hence $L$ is a $p$-group and the image of $P$ is all of $L$. Since
$X$ is irreducible of dimension at least two, $P\ne1$ and
Lemma~\ref{lem:proper-fixed-descent} with $R=P$ gives a contradiction.

\emph{Bounds for the fixed-space argument.}
Let $u_0=\gcd(u,2)$ if $l=1$ and $u_0=\gcd(u,r^{l/2}+1)$
otherwise. Write
\[
 Y=\prod_{\substack{q^k\parallel f\\q\ne p}}|\Sp(2k,q)|,\qquad
 S_*=(luf^2Y)_p,\qquad S_0=(lu_0f^2Y)_p,\qquad M_N=(l u_0f^2Y)_{p'}.
\]
Since $J_p=1$ when $p\mid f$, $|L|$ divides $luf^2Y$.
The images of $P_0$ and $(K\cap A)/N$ in $L$ consist of isometries,
since $P_0,K\cap A\le A=C_G(U)$. By the adjoint argument of Lemma~\ref{lem:second-adjoint},
the isometries in $U_1$ form a subgroup of order dividing $u_0$
(their scalars satisfy $z^2=1$ or $z^{r^{l/2}+1}=1$). Intersecting the series $U_1\le N_1\le A_1\le L$ with the
isometry subgroup shows that its order divides $lu_0f^2Y$. Hence
\[
 s\mid S_0,\qquad |P|\mid S_*,\qquad |K\cap A:N|\le M_N.
\]
We have $S_*\ge p$.
If $l=1$, then $L=A_1$, $f=2^k$, and $P_0$ embeds in $J_2=L/N_1$:
as $N_1/U_1$ is a $2$-group, its intersection with $N_1$ consists of
scalar isometries of odd order, hence is trivial. For $l=1$, if
$(f,p,s)\in\{(2,3,3),(4,3,3),(4,3,9),(4,5,5),(8,7,7)\}$,
Lemma~\ref{lem:small-binary-section-p-group} allows us to replace $Y$
by $1$ in $M_N$.

Finally, let $o$ be the multiplicative order of $p$ modulo $r$.
Since $E$ contains the $r$th roots of unity and $[E:E_0]=|P|/s$,
we have $o\mid a|P|/s$. Hence $a\ge o/\gcd(o,S_*/s)$. In particular $Q\ge p^{o_{p'}}$, a bound independent of $s$.

Faithfulness on $X$ gives $\nu_r(p)\le2m$.

\emph{Two cases requiring a finer count.}
In the following two cases we use the prime-order subgroup
argument of Section~\ref{sec:counting} rather than the general
bound \eqref{eq:relative-simple}.

First suppose $f=1$, $(r,m)=(2,5)$, $p\in\{3,5\}$ and
$s\le p$. Then $Q^c\ge25$, and Lemma~\ref{lem:conditional-semilinear}
gives $0\ne v\in C$ with $C_N(v)=1$. Identify $H=C_{K\cap A}(v)$
with its image in $L$. A $P$-invariant subgroup of $H$ meeting $U_1$ trivially
centralizes $P$, since $L/U_1$ is abelian. For each prime dividing
$|L/U_1|_{p'}$, at most $|C_{H\cap U_1}(P)|$ prime-order subgroups
of $C_H(P)$ project nontrivially to the corresponding subgroup of
$L/U_1$, by counting lifts of its generator.
As $u\mid33$ and $l=10$, for $p=3$ at most $1+2\cdot11=23$
prime-order subgroups suffice (including those in $U_1$).
For $p=5$, $P$ induces an automorphism of order five on $D$, so
$C_{H\cap U_1}(P)\le\mathbb F_4^*$ and at most $2+3=5$ suffice.
The counting argument of Section~\ref{sec:counting} gives
$w\in C$ with $C_H(w)=1$, a contradiction.

Next suppose $l=1$ and $(f,p,s)\in\{(2,3,3),(4,5,5)\}$.
Here $r$ is odd, since $r=2$ and $l=1$ would force $u=f=1$.
By Lemma~\ref{lem:conditional-semilinear} choose $0\ne v\in C$
with $C_N(v)=1$, and identify $H=C_{K\cap A}(v)$ with its image
in $L$. Then $H\le N_1$ by Lemma~\ref{lem:small-binary-section-p-group}, and $P_0$ acts
irreducibly on $N_1/U_1$. Every nontrivial $P$-invariant subgroup
of $H$ meets $U_1$ nontrivially, since otherwise it is abelian and projects to a
nonzero $P_0$-invariant totally isotropic subspace. Thus
one prime-order subgroup suffices in the counting argument,
which excludes these cases.

\emph{The case $f=1$.}
Suppose first that $h=1$. The isometries in $P_0$ meet
$R_1\le\mathbb F_r^*$ trivially, so $s\le m_p$. Also $M_N\le2m(e+1)$.
For odd $r$ and $m\ge4$, we have
\[
 3^{e/(3m)}\ge2m(e+1),
\]
as is seen first at $e=3^m$ (starting at $m=4$), and then by
monotonicity in $e$. The same inequality holds for $m=3$, $r\ge5$.
For $m=1$, we have $p\mid r-1$ since $p\mid 2u$ and $h=1$,
so $r\ge7$. For $m\le2$, or $(r,m)=(3,3)$, we have $s=1$ and
$p^{e(r-1)/(2r)}\ge2m(e+1)$, using $p\ge5$ if $r=3$.
Thus \eqref{eq:relative-simple} holds for odd $r$.

For $r=2$ we have $b=1$, so $p\mid m$. If $m\ge9$, then
$3^{2^{m-2}/m}\ge2m(2^m+1)$, which implies both inequalities
in \eqref{eq:relative-simple}. For $2\le m\le8$, the possibilities
are $(m,p)=(3,3),(5,5),(6,3),(7,7)$. The first is impossible since
$u\mid9$ and $b=1$; the last two satisfy \eqref{eq:relative-simple}
with $s\le3,7$ and $M_N\le260,258$, respectively. The case $(5,5)$
was excluded above.
This excludes $h=1$ in all semilinear cases.

Now suppose $f=1$ and $h>1$, and write $h=2k$ and $j=m/k$. Adjunction
inverts $R_1$, so $j$ is odd and at least three, and $b\mid r^k+1$.
If $j$ is a power of $p$, the impossibility of $bj\mid s$
proved above gives
$s\le bj/p\le bm/3$. Otherwise $j_{p'}\ge3$, so $m_p\le m/3$ and
$s\le bm_p\le bm/3$. Thus $s\le m(e^{1/3}+1)/3$.
Write $x=\log_2 e$. For $x\ge11$,
\[
 2^x\ge\tfrac43 x(x-1)(2^{x/3}+1),\qquad 3^{x-1}\ge2x(2^x+1).
\]
Both inequalities hold at $11$ and the ratios increase thereafter.
Thus $c\ge x-1$ and $M_N\le2m(e+1)\le3^{x-1}$,
so \eqref{eq:relative-simple} holds. It remains to consider $e<2^{11}$.

For odd $r$ and $m=3$, we have $k=1$, $r\ge5$ and $s\le b\le(r+1)/2$.
Thus $c\ge r(r-2)$ and $3^{r(r-2)}>6(r^3+1)\ge M_N$.
The only other possibility for odd $r$ with $e<2^{11}$ is
$(r,m,p)=(3,6,5)$, giving $s\le5$ and \eqref{eq:relative-simple}.

For $r=2$, the possible pairs $(m,p)$ are
$(3,3),(5,3),(6,5),(7,3),(9,3),(10,5)$.
The first is impossible, since $u\mid9$ and $b>1$ would make
both $u$ and $f$ powers of $p$.
The bounds on $s$ give $s\le3,5,3,9,5$, respectively, in the other cases.
For $m=7$, direct substitution gives \eqref{eq:relative-simple};
for $m=9,10$, use the preceding inequality for $m\ge9$ and $s\le m$.
For $(m,p)=(6,5)$, use $M_N\le156$, $Q\ge5$ and $s\le5$.
The case $(m,p)=(5,3)$ was excluded above.
This excludes $f=1$.

\emph{The case $f>1$.}
By Lemma~\ref{lem:cutoff16}, we have $e<2^{16}$.
Suppose first that $l=1$.
Then $r$ is odd, $f=2^k$, $2^{k-1}\mid m$, and $k\le4$ since
$r^m<2^{16}$. As in Lemma~\ref{lem:cutoff16}, Wolf's bound gives
$|K\cap A:N|\le 2^{1+13k/2}$. We use this bound or $M_N$ in
\eqref{eq:relative-simple}. If $k=4$, then $r=3$ and the symplectic
order formula gives $s\le25$, so $c\ge88$. If $k=3$ and $s=1$,
then $c\ge27$. Both cases satisfy $Q^c\ge 2^{1+13k/2}$.
For $k\le2$ and $s=1$, the only case with $r=3$ is $k=2$, $p=5$;
then $Q\ge25$, $c\ge3$ and $M_N\le4608$. If $k=2$, $r\ge5$,
then $c\ge10$ and $3^{10}>2^{14}$. For $k=1$, $r\ge5$ we have
$M_N\le48$ (at most $16$ if $p=3$), and $Q\ge81$ if $r=5$;
if $r\ge7$ then $c\ge3$. Thus \eqref{eq:relative-simple} holds whenever $s=1$ in this case.

Suppose $s>1$ and $k\le3$. The cases $(k,p)=(1,3),(2,5)$ have
already been excluded. For $(k,p)=(2,3)$, we have $M_N\le32$ by
Lemma~\ref{lem:small-binary-section-p-group} and
$c\ge\lceil r(r-1)/18\rceil$. Since $r\ge5$, these bounds imply \eqref{eq:relative-simple}:
$Q\ge81,9$ for $r=5,7$, respectively, and $c\ge7$ for $r\ge11$.
For $(k,p)=(3,3)$, we have $s\le81$ and
$c\ge\lceil r^3(r-1)/162\rceil$. If $r=5$, then $Q\ge81$ and
$c\ge4$; otherwise $c\ge13$ and $3^{13}>2^{41/2}$.
For $(k,p)=(3,5)$, $s=5$ and $c\ge6$; if $r=3$, then $Q\ge25$,
and otherwise $c\ge206$. In both cases $Q^c>2^{41/2}$.
Finally, for $(k,p)=(3,7)$, $s=7$, $M_N\le128$ by
Lemma~\ref{lem:small-binary-section-p-group}, and $c\ge4$.
As $r$ is odd, \eqref{eq:relative-simple} excludes $l=1$.

Suppose $f=2$ and $l=2t$. Then $r$ is odd; write $R=r^t$.
We have $e\ge R^2$, $Y=6$, and
\[
 s\mid t_p(R+1)_p6_p,\qquad sM_N\le48t(R+1).
\]
The valuation estimate in the proof of Lemma~\ref{lem:cutoff16}
gives $s\le3(R+1)/2$. If $t\ge2$, then $R=9$ or $R\ge25$.
In the first case $p=5$ and $s\le5$, giving $c\ge6$;
otherwise $c\ge2R^2/(9(R+1))>5$.
If $t=1$, the order restrictions give $r\ge5$.
For $r\ge19$, we have $c\ge r(r-1)/(3(r+1))>5$.
For $r=7,11,13,17$, use $s\le3(r+1)_3$ if $p=3$ and
$s\le(r+1)/2$ otherwise, again giving $c\ge6$.
For $r=5$ we have $p=3$, $s\le9$, $c\ge2$ and $Q\ge81$,
so $Q^c>M_N$.
In all other cases $3^c\ge81c$ since $c\ge6$, and $t\le R/4$.
Consequently
\[
 sQ^c\ge81sc\ge27R^2>48t(R+1)\ge sM_N.
\]
Thus \eqref{eq:relative-simple} holds for $f=2$ and even $l$.

Suppose $l=2$ and $f\in\{3,4\}$ with $r$ odd. Then $f\mid m$,
$u_0\mid r+1$ and $s\le9(r+1)/2$, since $(f^2Y)_p\le9$.
For $f=3$ we have $3\mid r+1$, so $r\ge5$; for $f=4$ we have $r\ge3$.
Except when $(r,f)=(5,3),(3,4)$, we obtain
\[
 c\ge\frac{r^{f-1}(r-1)}{9(r+1)}>9.
\]
As $3^c\ge1000c$ for integers $c\ge10$, it follows that
\[
 sQ^c\ge1000sc\ge500r^{f-1}(r-1)>2(r+1)f^2Y\ge sM_N,
\]
where the strict inequality holds at $r=11$ for $f=3$ and at $r=5$
for $f=4$ (use $Y\le24,720$, respectively), and the ratio increases
with $r$. For $(r,f)=(5,3)$, necessarily $p=3$, $s\le27$, $c\ge2$
and $Q\ge81$, so $Q^c>2(r+1)f^2Y$. For $(r,f)=(3,4)$,
necessarily $p=5$, $s\le5$, $c\ge6$ and $Q\ge25$, giving the same
conclusion. Thus \eqref{eq:relative-simple} holds in each case.

It remains to consider odd $r$ with $l=2$, $f\ge5$, and the cases
$l=2t\ge4$, $f>2$, together with $r=2$, $l=2$, $f>1$.
Write $R=r^t$. The restrictions $R^f\le e<2^{16}$,
$tf\mid m$, and $q\mid R+1$ for each odd prime $q\mid f$ leave
\[
 (r,t,f)=(3,1,8),(5,1,6),(2,1,9),(2,2,5),(2,5,3),(3,2,4),(3,2,5).
\]
Indeed, for odd $r$ and $t=1$ we have $r\le7$; for $t\ge2$,
$R\le40$ and $R\in\{9,25,27\}$, with $R=25,27$ impossible.
For $r=2$, $1\le t\le5$ and $f$ is odd. If $t=1$, then $f=3$ or $9$;
if $t=3$, then $f=3$. In either case $f=3$ forces $p=3$ and $u$ a
power of $3$, which was excluded above.

In the seven remaining cases, the symplectic order formula gives
$s\le125$ and $sM_N\le2t(R+1)f^2Y<10^9$; for $(2,2,5)$ we
have $p=3$ (if $p=5$, both $u$ and $f$ are powers of $p$), so
$s\le3$; for $(2,1,9)$ we have $p=5$ and $s\le5$.
Thus $c\ge18$ throughout: for odd $r$ use $e\ge3^8$, for $(2,1,9)$
use $e\ge512$ and $s\le5$,
for $(2,5,3)$ use $e\ge2^{15}$, and for $(2,2,5)$ use $e\ge2^{10}$
and $s\le3$. Since $3^c\ge10^7c$ for $c\ge18$, we obtain
\[
 sQ^c\ge10^7sc\ge10^7e/4>10^9>sM_N.
\]
As $Q^c>10$, \eqref{eq:relative-simple} holds in every remaining case.
This completes the proof.
\end{proof}

\section*{Acknowledgments}
The author was partially supported by the Simons Foundation Award No.~918096.
OpenAI's ChatGPT was used for mathematical exploration and editorial assistance.
The author is responsible for the contents of the paper.

\end{document}